%% file: TheCantorvalStructureOfDigitTiles.tex
\documentclass[a4paper,11pt]{amsart}
\usepackage{amsmath, amssymb, amsthm}
\usepackage{a4wide}
\usepackage[T1]{fontenc}
\usepackage{xcolor}
\usepackage{graphicx}
\usepackage{float}
\usepackage{array,enumerate}
\usepackage{subdepth}
\usepackage{fullpage}
\usepackage{tikz}
\usetikzlibrary{arrows.meta,positioning,calc}

\theoremstyle{plain}
\newtheorem{theorem}{Theorem}[section]
\newtheorem{proposition}[theorem]{Proposition}
\newtheorem{lemma}[theorem]{Lemma}
\newtheorem{coro}[theorem]{Corollary}

\theoremstyle{definition}
\newtheorem{remark}[theorem]{Remark}
\newtheorem{definition}[theorem]{Definition}
\newtheorem{conjecture}[theorem]{Conjecture}

\theoremstyle{definition}
\newtheorem{example}{Example}
\AtBeginEnvironment{example}{%
  \pushQED{\qed}%
}
\AtEndEnvironment{example}{\popQED\endexample}

\newtheorem*{example*}{Example}
\newtheorem*{ntn*}{Notation}
\newtheorem*{conj*}{Conjecture 1.2}

\newcommand{\defword}[1]{\emph{#1}}

\newcommand{\R}{\ensuremath{\mathbb{R}}}
\newcommand{\Z}{\ensuremath{\mathbb{Z}}}
\newcommand{\N}{\ensuremath{\mathbb{N}}}
\newcommand{\calD}{\ensuremath{\mathcal{D}}}

\newcommand{\fractile}{\ensuremath{\mathfrak{t}}}

\DeclareMathOperator{\diam}{diam}
\DeclareMathOperator{\vol}{vol}
\newcommand{\spand}{\ensuremath{\mathcal{I}_{\calD}}}
\renewcommand{\geq}{\geqslant}
\renewcommand{\leq}{\leqslant}

\newcommand{\ts}{\hspace{0.5pt}}

\newcommand{\myfrac}[2]{\frac{\raisebox{-2pt}{$#1$}}
      {\raisebox{0.5pt}{$#2$}}}
\newcommand{\defeq}{\mathrel{\mathop:}=}

\title{The Cantorval structure of digit tiles}
\author{Natalie Priebe Frank} 
    \address{Department of Mathematics and Statistics, Vassar College,
    124 Raymond Avenue, Box 248, Poughkeepsie, NY 12604, USA}
    \email{nafrank@vassar.edu}
\author{Jan Maz\'{a}\v{c}}
    \address{Department f\"{u}r Mathematik, Friedrich-Alexander-Universit\"{a}t Erlangen-N\"{u}rnberg,
    Cauerstraße 11, 91058 Erlangen, Germany}
    \email{mazacj@math.fau.de}
    \urladdr{https://sites.google.com/view/mazac-math}
\author{May Mei}
    \address{Department of Mathematics, Denison University,
    100 West College Street, Granville, OH 43023, USA}
    \email{meim@denison.edu}
\author{Petra Staynova}
    \address{Department of Computing, University of Derby,
    Kedleston Road, Derby DE22 1GB, United Kingdom}
    \email{petra.staynova@gmail.com} 
\author{Kitty Yang}
    \address{Department of Mathematics, University of North Carolina Asheville,
    One University Heights, Asheville, NC 28804, USA}
    \email{kyang2@unca.edu}

\begin{document}

\begin{abstract}
A Cantorval is a subset of $\mathbb{R}$ that combines the properties of both an interval and a Cantor set. In particular, Cantorvals have been observed in the study of sumsets of Cantor sets, but ``natural'' occurrences are still relatively rare in the literature. In this paper, we show that digit tiles \fractile\ arising from digit systems are Cantorvals. We calculate the Hausdorff dimension of the boundary for a special class of digit tiles and provide numerical evidence about its asymptotic behavior.
\end{abstract}

\maketitle
\section{Introduction}\label{sec:intro}

A \defword{Cantorval} is a compact subset of $\R$ with uncountably many connected components, none of which are isolated, that is equal to the closure of its interior. With the additional property that the boundary of its interior is a Cantor set, it is called an \defword{$M$-Cantorval} or \defword{symmetric} Cantorval. The notion was introduced by Mendes and Oliviera \cite{MenOli} while studying sums of two homogeneous Cantor sets, and later explored further in \cite{MorMor}. Cantorvals also appear in the study of achievement sets of a given vanishing sequence, i.e.,  the set of the sums of its summable subsequences, as initiated by \cite{Kakeya}; see also \cite{Nitecki, GlMar,BFGPS,BBFS} for details and connections with certain affine iterated function systems. Recently, it was shown that Cantorvals naturally appear as acceptance windows in model set description of unimodular binary Pisot substitutions \cite{BGM24}. In this paper, we provide a straightforward construction technique, namely digit systems, that can generate many examples of sets with this complicated topological property.
\medskip

To define a digit system, choose $Q \in \Z$ with $Q>1$ to be the \defword{expansion factor} and then choose a finite subset $\calD \subseteq \Z$ to be the \defword{digit set}. The pair $(Q,\calD)$ is called a~\defword{digit system}. We say that a digit system is \defword{primitive} if the greatest common divisor of the elements of $\calD-\calD$ is 1.  When $\calD$ is a full set of coset representatives of $\Z/Q\Z$, it is known as a \defword{standard} digit system. In this paper we are concerned only with standard, primitive digit systems.

Digit systems recursively encode subsets of the integers. Let $\calD_0:= \calD$, and define
\[ 
\calD_{n} \, := \, \{Qx +d \, : \, x\in \calD_{n-1}, \ d\in \calD \} \, = \, Q\calD_{n-1} + \calD \, .  
\] 
The above notation refers to element-wise set addition and multiplication. As a limiting object, we define $\calD_\infty \defeq \bigcup_{n\in\mathbb{N}} \calD_n$. If we require $0 \in \calD$, then the sets $\calD_n$ are nested and so it is reasonable to define 
\[ 
\calD_\infty \, \defeq \, \lim_{n\to \infty} \calD_n \, .
\]
\begin{example}\label{ex:primary}
As a guiding example, let us consider the digit system with $Q=3$ and with  $\calD=\{-1,0,4\}$. Following our previous definitions, we have
\begin{align*}
    \calD_0&\, =\, \{-1,0,4\} \textrm{ and }\\
    \calD_1&\, =\, (3 \cdot (-1) + \calD) \, \cup \,  (3 \cdot 0 + \calD) \, \cup \,  (3 \cdot 4 + \calD) \, =\, \{-4, -3, 1\} \, \cup\,  \{-1, 0, 4\} \, \cup \, \{11, 12, 16\}\\
    &\, =\, \{-4, -3, -1, 0, 1, 4, 11, 12, 16\} \, \supseteq \, \calD_0 \, .
\end{align*}
Note that $-2 \not\in \calD_n$ for any $n$ in this example, and thus neither are the sets obtained from $-2$ by iteration of multiplication by 3 and addition of $\calD$. The fact that $\calD_\infty$ contains all \emph{positive} integers is proved in \cite{FMY25}.
\end{example}

Alternatively, if one prefers to work with contractions, for each $d\in\calD$, one may define affine functions $q_d:\mathbb{R} \to \mathbb{R}$ given by $q_{d}(x) = \frac{x+d}{Q}$ for each $d\in \calD$. These give rise to an iterated function system (IFS) for any non-empty compact $A \subseteq \R$
\begin{equation}
\label{eq:IFS}
F(A) \, := \, \bigcup_{d\in \calD} q_d(A)  \, = \, Q^{-1}\Big(\bigcup_{d\in \calD} A + d\Big)\, . 
\end{equation}
The \defword{digit tile} $\fractile = \fractile(Q,\calD)$ is the attractor of this IFS, i.e., it is the unique nonempty compact set satisfying $F(\fractile) = \fractile$, as a consequence of the Banach contraction principle. Consequently, the tile can be decomposed into disjoint scaled copies of itself as
\begin{equation}
\label{eq:IFSattr}  
\fractile \,  = \, \bigcup_{d\in \calD} Q^{-1}\big(\fractile + d \ts \big)\, . 
\end{equation}

\begin{figure}[ht]
\label{fig:Cantorval-first}
\includegraphics[width=.75\textwidth]{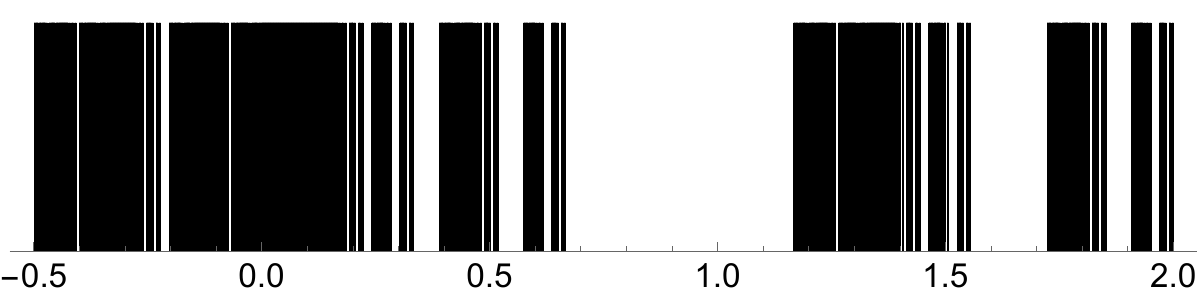}\\
\includegraphics[width=.75\textwidth]{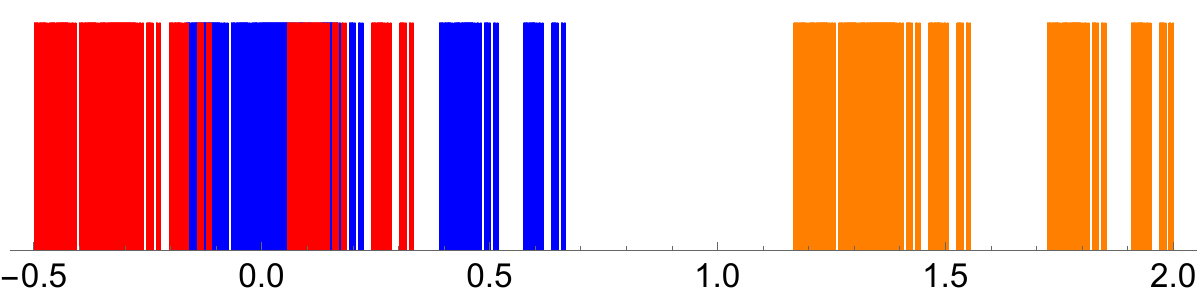}
\caption{Top: digit tile $\fractile$ for $Q=3$ and $\calD=\{-1,0,4\}$. For visualization purposes, elements of $\fractile$ are extended vertically. Bottom: The breakdown of~$\fractile$ from equation \eqref{eq:exIFSattr}. Note that the interiors of the three sets do not overlap.}
\end{figure}

\begin{example} (Continuing \ref{ex:primary}.)
The system $Q = 3$, $\calD = \{-1,0,4\}$ induces the IFS with functions
\[ 
q_{-1}(x)\, =\, \myfrac{x}{3}-\myfrac{1}{3}, \quad q_{0}(x)\,=\,\myfrac{x}{3}, \quad q_4(x)\, =\, \myfrac{x}{3}+\myfrac{4}{3} \, .
\]
The digit tile $\fractile$ satisfies  
\begin{equation}
\label{eq:exIFSattr} 
\fractile \, =\, \myfrac{1}{3}\left(\fractile-1 \right) \, \cup \, \myfrac{1}{3}\fractile \, \cup \, \myfrac{1}{3}\left(\fractile+4\right) \, .   
\end{equation}
Figure~\ref{fig:Cantorval-first} shows the digit tile $\fractile$. Finite-resolution depictions of such sets are necessarily limited and can be misleading. In particular, although the neighborhood of $0$ appears filled, one can verify that $0$ is a boundary point of $\fractile$. Magnification of the figure reveals additional fine-scale structure.
\end{example}

The literature concerning digit systems goes back to the earliest discussions of fractals in the 1980's. 
It has several highly active main threads that pass through until the early 2000s, when many of the questions had been settled. 
Interest in digit systems began with the fact that they are a reliable and easy way to make fractals, so they served as a handy laboratory for those figuring out basic properties of fractals; see, for example, \cite{Hutch, Ken92,GH94}. 
For instance, the fact that digit tiles are the closure of their interior was proved in varying degrees of generality in \cite{DKV00}. 

Another question studied in great detail and generality was whether the digit tile is a~\defword{lattice tile}, in the sense that $\mathbb{R}$ can be periodically tiled by translates of $\fractile$. 
The matter was settled in one dimension by Lagarias and Wang in \cite{LW96I}, which followed their multidimensional works \cite{LW96, LW97}.

The question of whether $\calD_\infty = \Z^n$ or not is a property called \defword{completeness} in the earliest reference we found on this subject, by Matula \cite{Mat82}. 
Complete digit systems give rise to \defword{numeration systems} and can be used to obtain \defword{radix representations} for $\Z$ or $\Z^n$. For digit systems in $\Z^n$, primitivity implies that the lattice generated by $\calD -\calD$ is $\Z^n$. 
Bandt \cite{Ban91} shows that for any linear expansive map with an integer matrix and a corresponding residue system, the resulting digit tile functions as a ``unit interval'' for the system.  Just as every real number in $[0,1]$ has a~base-$10$ expansion, every point in $\R^n$ can be represented through the expansion of the tile under the mapping.  Having this hierarchical structure allowed for different applications, among them the use of tiles of complete digit systems as support for Haar-type wavelet bases~\cite{GH94}. The tiling property ensures the orthogonality and completeness necessary for a multi-scale decomposition of the Laplacian. 

Over the next decades, equivalent conditions for completeness, some tailored to applications and some to topological or other properties of the systems, were developed. Many of the results on this type of completeness are summarized in the ten-part Theorem 4.3 compiled by Vince in the survey \cite{Vin00}.

In this paper, we introduce yet another application of digit tilings --- namely, that they can be used as a natural way to generate Cantorvals.  We study the nature of the digit tile $\fractile$ and add to the literature on the topology of digit tiles the following result.
\begin{theorem}
    \label{thm:intervalorcantorval}
    Let $Q>1$ be an integer and let $(Q, \calD)$ be a standard, primitive digit system. If~$\calD$ is a~set of consecutive integers, then the digit tile $\fractile$ is an interval. Otherwise, $\fractile$ is a~Cantorval.
\end{theorem}

The proof of Theorem~\ref{thm:intervalorcantorval} is divided into two main parts: Proposition~\ref{prop:interval} for consecutive digits and Theorem~\ref{thm:cantorval} for the proof in the non-consecutive case. The straightforward proof of the former appears in Section~\ref{sec:fractileprops}, where we also include several known properties collected from the literature. The latter requires a proof that the boundary is a Cantor set, a fact we establish in Section \ref{sec:contact_matrix}. The most nontrivial portion of the proof is that the boundary of $\fractile$ has fractal dimension strictly between $0$ and $1$. 

As a coda to the paper, in Section~\ref{sec:conjecture}, we discuss two families of digit systems. We include a conjecture concerning the asymptotic behavior of boundary dimension. 
\begin{conjecture}
Let $\fractile_{k}$ be the digit tile corresponding to $\bigl(3,\{-1,0,3k+1\}\bigr)$. Then, 
\[
\lim_{k\to \infty} \dim_H \partial\ts\bigl(\fractile_k\bigr) \, =  \, 1\, .
\]
\end{conjecture}
\noindent We provide numerical evidence for this conjecture, which is moreover supported by claims in \cite[Sec.~2]{Kees99}.

\section{Properties of $\fractile$}
\label{sec:fractileprops}
In this section, we establish basic properties of $\fractile$ and include a simple proof that $\fractile$ is an interval of length one in the case that digits are consecutive. We also collect from the literature several relevant results that are needed to prove the non-consecutive case in the following section.

\subsection{Basic properties of $\fractile$}
Assume that $(Q, \calD)$ is a standard digit system, so that $\calD$ is a full set of coset representatives of $\Z/Q\Z$.
For convenience, we write $\calD = \{d_{0},\, \dots, \, d_{Q-1} \}$ with
\[ 
d_i \, \equiv \, i \mod Q \qquad \mbox{for all } 0\leqslant i\leqslant Q-1\, .
\]
We also denote by $d_{\mathrm{min}}$ the smallest and by $d_{\mathrm{max}}$ the largest element of $\calD$. Recall that the digit tile $\fractile$ is compact as it is the attractor of the IFS given in \eqref{eq:IFS}. Moreover, it follows from the IFS construction that the left and right most points $t_{\mathrm{min}}$ and $t_{\mathrm{max}}$ of $\fractile$ satisfy
\[ Q \ts t_{\mathrm{min}} \,=\, t_{\mathrm{min}} + d_{\mathrm{min}} \qquad \mbox{and} \qquad Q \ts t_{\mathrm{max}} \,=\, t_{\mathrm{max}} + d_{\mathrm{max}}\, . \]

This observation leads to a handy localization lemma.
\begin{lemma}
\label{lem:localisation}
The digit tile $\fractile$ satisfies 
\[ 
\fractile \, \subseteq \, \spand \, = \, \left[\myfrac{d_{\mathrm{min}}}{Q-1},\,  \myfrac{d_{\mathrm{max}}}{Q-1}\right], \qquad \mbox{and} \qquad L=\diam(\fractile) \,=\, \myfrac{d_{\mathrm{max}}-d_{\mathrm{min}}}{Q-1} \, . 
\]
\end{lemma}
\noindent Here, we introduce the notation $\spand$ for the convex hull of $\fractile$, and we will refer to it as the \defword{span} of $\fractile$.

The next lemma shows that translating a digit set results in the translation of its digit tile.
\begin{lemma}
\label{lem:translation}
For any $p\in \Z$, the digit tile for the system $(Q, \calD + p)$ satisfies
\begin{equation}
    \fractile\ts (Q,\calD +p) \, =\, \fractile\ts (Q,\calD) + \myfrac{p}{Q-1}\, .
\end{equation}
\end{lemma}
\begin{proof}
Observe that if one shifts the digit tile $\fractile$ by  $j \in \Z$,
\[
\fractile +j \, = \, \bigcup_{d\in\calD}\bigl( \myfrac{1}{Q}(\fractile + d) + j \bigr) \, = \, \bigcup_{d\in\calD}\myfrac{1}{Q}\bigl( (\fractile + j) + d + (Q-1)j \bigr) \, . 
\]
That is, $\fractile + j = \fractile(Q, \calD + (Q-1)j)$. The value $ j = \frac{p}{Q-1}$ yields the desired claim.
\end{proof}

Having this result, we can, without loss of generality, assume that $d_\mathrm{min} = d_0 = 0$, as we will do from now on.

\subsection{Several ways to understand $\fractile$}

The first way we invite the reader to understand $\fractile$ is through Hutchinson's theorem~\cite{Hutch}. We consider $H(\spand)$ to be the space of all nonempty compact subsets of $\spand$, which can be shown to be compact in the Hausdorff metric. The digit system induces an IFS, which is a~continuous self-map $F: H(\spand) \to H(\spand)$ given by \eqref{eq:IFS} as $F(A) = Q^{-1}\left(\bigcup_{d \in \calD} A + d \right)$. It is not hard to show this map is a contraction in the Hausdorff metric and therefore has a~unique fixed point $\fractile \in H(\spand)$, with
\[
\fractile \, = \, F(\fractile) \, .
\]

\begin{figure}[ht]
    \centering
    \includegraphics[width=0.4\linewidth]{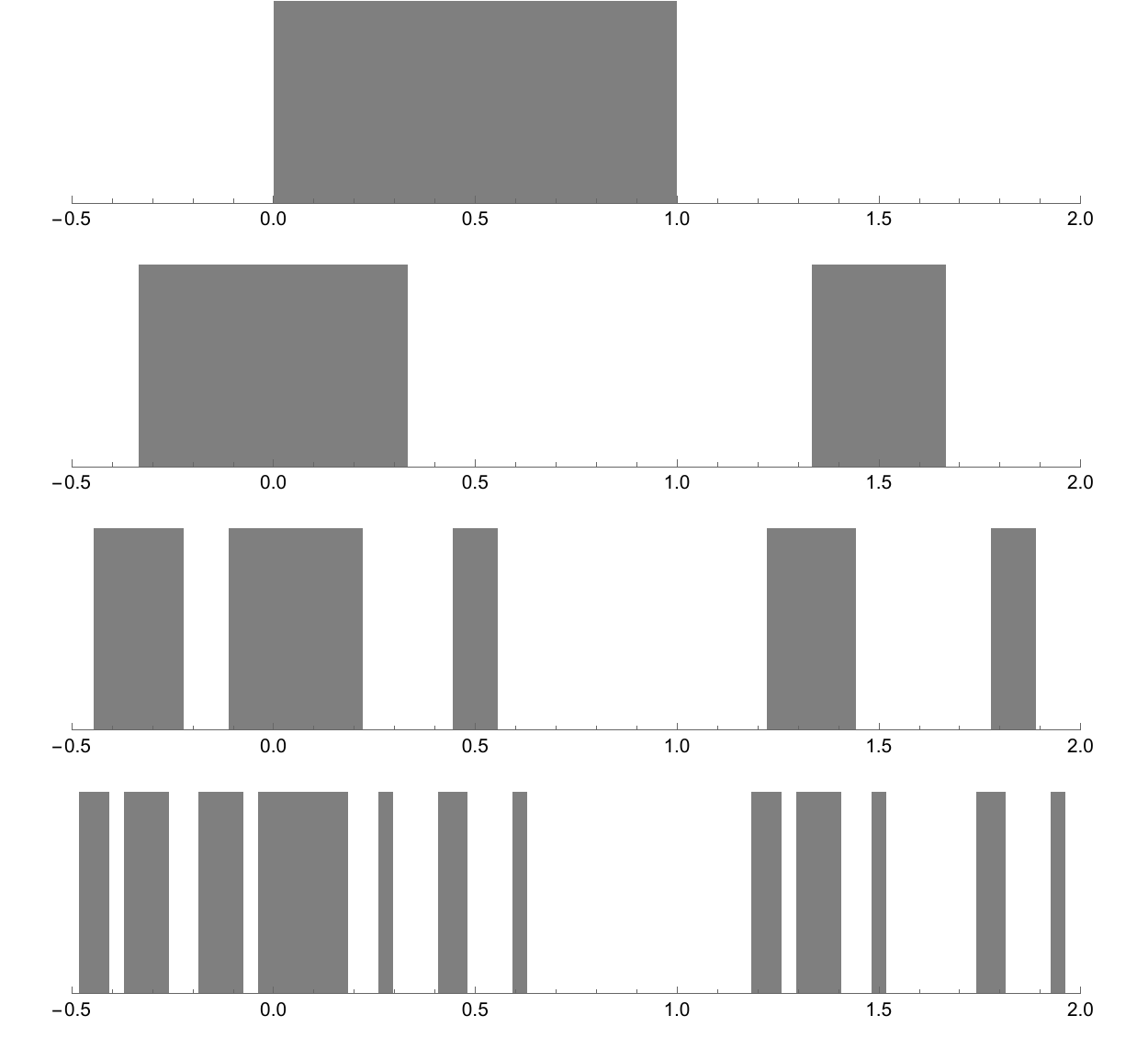} 
    \includegraphics[width=0.4\linewidth]{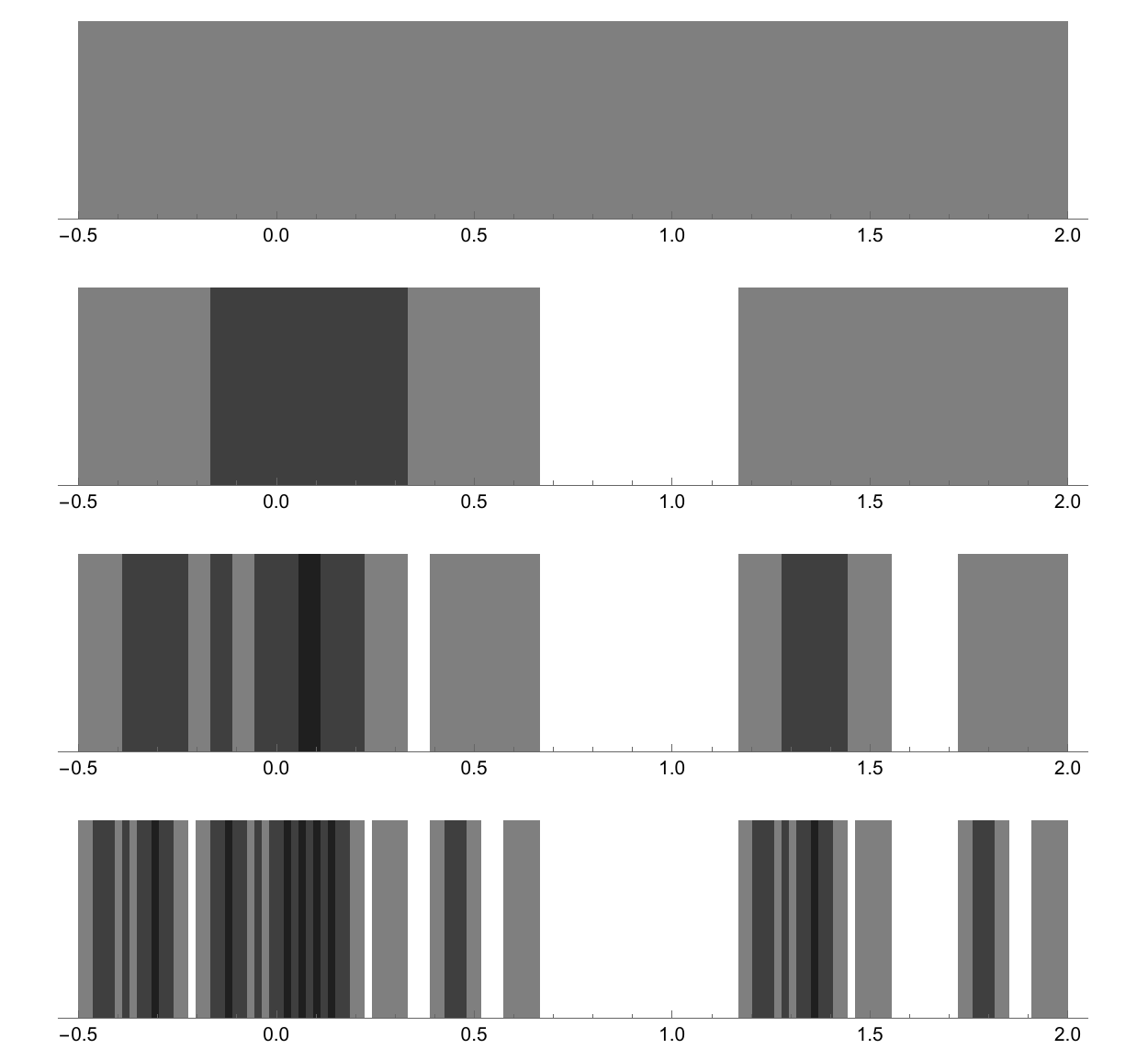} 
    \caption{Approximating $\fractile$ with different initial sets and three iterates under the IFS.}
    \label{fig:waystoseefractile}
\end{figure}

Another way to think of $\fractile$ is as being the limit of the IFS with any nonempty starting set $A_0 \in H(\spand)$. This can be seen to converge to $\fractile$ in the Hausdorff metric since $F$ is a~contraction. This implies that
\[
\fractile \, = \, \lim_{n \to \infty} F^n(A_0) \, .
\]
One natural choice is $A_0 = [0,1]$. In this case, the first three iterates of our main example look like the left side of Figure \ref{fig:waystoseefractile}. As we iterate the initial set $[0,1]$ through the IFS, the only possible intersections of the images of $[0,1]$ are on their boundaries. 

We can also generate $\fractile$ beginning with the entire relevant space, so $A_0=\spand=[0,\frac{d_{\textrm{max}}}{Q-1}]$. As we see from the right of Figure \ref{fig:waystoseefractile}, the images of $\spand$ overlap with one another since the diameter is greater than one. An advantage is that the iterates $F^n(\spand)$s are nested and so 
\[
\fractile \, =\,  \bigcap_{n = 1}^\infty F^n(\spand) \, .
\]
Moreover, all forward images of the endpoints are guaranteed to be in $\fractile$.

The last way we present here is perhaps one of the original ways that digit tiles were conceptualized, as in \cite{Mat82}, via polynomials with coefficients in $\calD$. We  construct elements of the digit sets $\calD_n$ as sums $\sum_{j = 0}^{n-1} Q^j d_j,$ where $d_j\in \calD$ for all $j$. That is, $\calD_n$ can be thought of as the set of all polynomials of the form $p(x) = \sum_{j = 0}^{n-1} d_j x^j $, evaluated at $x = Q$. It can be shown that 
\[
\fractile \, = \, \lim_{n \to \infty} Q^{-n}\calD_n   \, = \, \bigg\{\sum_{k=0}^N d_k \ts Q^{-k} \,: \, N\in \mathbb{N}, \ d_k\in \calD \bigg\} \, .
\] 
Each term in the limit is the set of all polynomials of degree $n$ with coefficients in $\calD$, except that now they are evaluated at $x = 1/Q.$ Note that this way is equivalent to the second way, but beginning with $A_0 = \calD$ itself. The images in Figure~\ref{fig:Cantorval-first} are actually $3^{-n}\calD_n$ for a~moderately large value of $n$.

\subsection{More properties of $\fractile$}
We now prove the first part of Theorem \ref{thm:intervalorcantorval}, the case that the digit set $\calD$ consists of consecutive integers. 

\begin{proposition}
\label{prop:interval} 
Let $Q>1$ be an integer and let $\calD$ be a set of $Q$ consecutive integers. Then, the digit tile $\fractile$ is an interval of length one.
\end{proposition}
\begin{proof}
By Lemma~\ref{lem:translation} we assume, without loss of generality, that $\calD = \{0,1, \dots Q-1\}$. In that case, since $[0,1]$ is a compact set satisfying equation \eqref{eq:IFSattr}, it must be the unique attractor of the IFS. Thus, $\fractile = [0,1]$.
\end{proof}

If $\calD$ is non-consecutive and $(Q, \calD)$ is primitive, $\diam(\fractile) \geqslant1+ \frac{2}{Q-1},$ but $\vol(\fractile)$ remains 1. Therefore, $\fractile$ contains a gap in the form of an open interval. The proof that $\fractile$ must, in this case, be a Cantorval makes use of known properties of~$\fractile$. Our simple one-dimensional situation allows us to cite references representing the foundational sources for the field, but it is worth noting that the literature abounds with generalizations.

\begin{theorem}[Multiple authors]
\label{thm:properties_general} 
Let $Q \in \Z$ with $|Q|>1$, let $\calD$ be a full set of coset representatives of $\Z/Q\Z$, and let $\fractile$ denote the corresponding digit tile. Then 
\begin{enumerate}[(i)]
    \item \label{item:closureofinterior} $\fractile$ is the closure of its interior, \cite[Thm. 1]{Ban91}
    \item \label{thm:measurezero}$\vol(\partial \fractile) =0$ (where $\vol$ denotes the Lebesgue measure),  \cite{Gil86, Kees99}
\end{enumerate}
    When $(Q,\calD)$ is also \defword{primitive}, 
\begin{enumerate}[(i)]\addtocounter{enumi}{2}
    \item \label{thm:measureone}$\vol(\fractile) = 1$, \cite[Thm. 2.3]{GH94}
    \item \label{thm:tilesperiodically}$\fractile$ tiles $\R$ periodically with period $1$ (the digit tile is a fundamental domain of $\Z$ viewed as a~lattice in~$\R$). \cite[Thm. 2.3]{GH94}
    \item \label{thm:well-behavedboundary} 
        If $A_0 = [-.5,.5],$ and we write $A_n = F^n(A_0)$, we have 
    \begin{equation}
    \partial \fractile \, = \, \lim_{n \to \infty} \partial A_n \, . 
    \label{eq:wellbehavedboundary}
    \end{equation} 
\end{enumerate}
\end{theorem}

Matula has the following characterization of completeness in one dimension. Theorem 5 of \cite{Mat82} can be restated in our current terminology and notation as follows. 

\begin{theorem}[{}]
The digit system $(\calD,Q)$ is complete if and only if 
\[
\widetilde{\calD}_n \, = \, \{P(Q): P\in \calD[X], \deg(P) \leqslant n\}\, = \,\bigcup_{k=0}^n \calD_k
\]
contains no nonzero multiple of $Q^n-1$ for all $n$.
\end{theorem}

\begin{remark}
    Since we assume $0\in \calD$, we have $\widetilde{\calD}_n = \calD_n$, so it is sufficient to check Matula's condition on iterated digit sets.
    However, if $0 \notin \calD$, it is not difficult to see that $\widetilde{\calD}_n = \bigcup_{k=0}^n \calD_n$ using a containment/cardinality argument.
\end{remark}

The condition that $\fractile$ contains $0$ in its interior is called \defword{purity}. In Theorem 4.3 of the survey \cite{Vin00}, it is proved that this condition is equivalent to completeness.
The digit system $(3, \{-1, 0, 4\})$ from Example \ref{ex:primary} is not complete since we have seen that $-2 \notin \calD_\infty$. Of course, 4 is a multiple of $3-1=2$, so Matula's condition is verified. Interestingly, this implies that $0$ is not in the interior of $\fractile$ shown in Figure~\ref{fig:Cantorval-first}.

\section{Proof of main theorem}
\label{sec:proof}
Central to the proof of the main theorem is the fact that when there are gaps in the digit set, the Hausdorff dimension of the boundary is greater than 0. We will prove this by establishing a~graph-directed iterated function system (GIFS) on $\partial\fractile$. We use the fact that, given a GIFS, the Hausdorff dimension of its attractor is bounded below by $\frac{\log \lambda}{\log Q}$, where $\lambda$ is the Perron--Frobenius eigenvalue of the adjacency matrix of the underlying graph \cite[Theorems 3, 4]{MauWil}. This is a more difficult step than one might imagine. The method of proof is perhaps most easily understood via generalization from an example. Example~\ref{ex:boundary} is not chosen because it is the most general, as $Q$ is a prime, but because it is complex enough to illustrate key ideas and obstacles encountered in the proof. Before we move to the example and to the proof, we recall several notions that allow us to describe the boundary of a fractile $\fractile$. 

As we do throughout this paper, suppose $(Q,\calD)$ is a standard, primitive digit system with $d_{\textrm{min}}=0$. Recall that $L=\frac{d_{\mathrm{max}}}{Q-1}$ is both the diameter of $\fractile$ and the average distance between the digits in $\calD$. We have the associated IFS \eqref{eq:IFS} for compact subsets $A\subseteq[0,L]$. To set up a GIFS for the boundary of $\fractile$, we first observe that 
\[
\partial\fractile=\bigcup_{j\in\mathbb{Z},\ j\neq0}\fractile\cap(\fractile-j) \, ,
\]
as $\Z +\fractile$ is a tiling of $\R$. 
In reality, we need not search over all integers and the diameter of the fractile provides a bound, so  
\[
\partial \fractile=\bigcup_{j\in\{-\lfloor L\rfloor,\ldots,\lfloor L\rfloor\}\setminus\{0\}}\fractile\cap(\fractile-j) \, .
\]
But $\fractile\cap(\fractile+j)=\left(( \fractile-j)\cap\fractile\right)+j$, so we can consider the class of overlaps $\fractile\cap(\fractile-j)$, where $j\in\{1,2,\ldots,\lfloor L\rfloor\}$. 
We introduce the notation
\[
\partial_j\fractile\, :=\, \fractile\cap(\fractile-j)
\]
for $j\in\{1,2,\ldots,\lfloor L\rfloor\}$, which we sometimes refer to as the \defword{$j$-boundary}.

\begin{definition}
We call $j\in\{1,2,\ldots,\lfloor L\rfloor\}$ a \defword{nontrivial overlap} if $F(\fractile)\cap F(\fractile-j)\neq\varnothing$. The set of non-trivial overlaps will be denoted $V$.
\end{definition}

Now, we can construct the Mauldin--Williams graph \cite{MauWil} associated to the digit system $(Q,\calD)$. 

\begin{definition}
    The \defword{Mauldin--Williams graph} (MW graph) of a digit system $(Q, \calD)$ is an oriented (multi-)graph $(V,E)$, where 
    the \defword{vertex set $V$} is the set of all non-trivial overlaps and the \defword{edge (multi-)set} $E_{jk}$ contains an edge from $j$ to $k$ for each copy of $Q^{-1}\partial_k\fractile$ appearing in $F(\fractile)\cap F(\fractile-j)$. Each edge is associated with the ratio $Q^{-1}$.
\end{definition}

As $F(\fractile) = \fractile$, for a fixed $j$, we analyze the possible edges by considering the following intersections
\[
\fractile \cap (\fractile - j) \, =\,  F(\fractile) \cap \left(F(\fractile)-j\right) \, .
\]
Multiplying the equation by $Q$ yields 
\begin{align*}
    Q \left( \fractile \cap (\fractile - j) \right)
    &\,=\, QF(\fractile) \cap \left( QF(\fractile)-jQ \right) \,=\, \Bigl( \bigcup_{d \in \mathcal{D}} \fractile + d \Bigr) \cap \bigcup_{d' \in \mathcal{D}} (\fractile + d' - jQ) \\
    &\,=\, \bigcup_{d, d' \in \mathcal{D}} (\fractile + d' - d -jQ ) \, ,
\end{align*}
and a nontrivial intersection occurs only when $d' - d - jQ \in \left\{ \pm 1, \pm2, \cdots, \pm L \right\}$. Thus, $\partial_k \fractile$ contributes an edge to $E_{jk}$ for each pair of digits $(d',d)\in \calD\times\calD$ for which
\begin{equation}
\label{eq2}
|d'-d-jQ|\,=\, k \,.
\end{equation}

\begin{remark}
The preceding paragraph shows that the adjacency matrix of a MW graph is the \emph{contact matrix} as defined in \cite{GH94}. We note, however, that the original definition of the contact matrix is less geometric.  
\end{remark}

Now, we can move to the example. 
\begin{example}
\label{ex:boundary}
Let $Q=3$ and $\mathcal D=\{0,1,8\}$. We have $d_0 = 0, d_1 = 1,$ and $d_2=d_{\mathrm{max}} = 8$. We know that $\fractile \subseteq [0, \frac{d_{\mathrm{max}}}{Q-1}]=[0,4]$. This implies that the boundary of $\fractile$ is equal to
\[
\partial\fractile \, =\, \bigcup_{j\in\mathbb{Z},\ j\neq0}\fractile\cap(\fractile-j)
\,=\, \bigcup_{j=1}^4\bigl(\fractile\cap(\fractile-j)\bigr)\cup \bigl(\fractile\cap(\fractile+j)\bigr) \, . 
\]
Moreover, since $\fractile \cap (\fractile - j) = (\fractile \cap (\fractile + j))-j,$ we identify four possible translation classes of distinct overlaps that together create $\partial \fractile$. 

To derive the GIFS for $\partial \fractile$, recall that 
\[
\fractile \, =\, F(\fractile)\, =\, \frac{\fractile}{3}\cup\frac{\fractile+1}{3}\cup \frac{\fractile+8}{3}\,.
\]
Therefore, we determine the composition of $F(\fractile) \cap (F(\fractile) - j)$ for $j = 1, 2, 3, 4$.  Multiplying by $3$ gives us the overlaps
\[
\bigl(\fractile\cup (\fractile + 1) \cup (\fractile + 8) \bigr)\, \cap \, \bigl((\fractile - 3j) \cup (\fractile -3j + 1) \cup (\fractile - 3j+ 8) \bigr) \, .
\]
To determine the MW graph, we consider the vertex set $ V = \{1, 2, 3, 4\}$.  Then, the edge sets are determined by the number of edges of each type in the intersections above. Note that each intersection takes the form 
\[
(\fractile + d) \cap (\fractile + d' - 3j) \, = \,  (\fractile \cap (\fractile + d' - d - 3j)) + d, \text{ where } d, d' \in \calD \, .
\]
That means we need to count how many times we see triples $(d, d', k)$ for which $d' - d - 3j$ gives a nontrivial overlap.
The edge set for the MW graph contains one edge from $j$ to $k$ for each triple. 

A convenient way to organize the information is in difference tables, of the form $d' - d - 3j$, 
\[
\begin{tabular}{c|ccc}
$d'-d-3$ & $0$ & $1$ & $8$ \\ \hline
$0$ & $\boxed{-3}$ & $\boxed{-4}$ & $-11$ \\
$1$ & $\boxed{-2}$ & $\boxed{-3}$ & $-10$ \\
$8$ & $5$ & $\boxed{4}$ & $\boxed{-3}$
\end{tabular}
\hspace{2cm}
\begin{tabular}{c|ccc}
$d'-d-6$ & $0$ & $1$ & $8$ \\ \hline
$0$ & $-6$ & $-7$ & $-14$ \\
$1$ & $-5$ & $-6$ & $-13$ \\
$8$ & $\boxed{2}$ & $\boxed{1}$ & $-6$
\end{tabular}\]
\vspace*{3mm}
\[\begin{tabular}{c|ccc}
$d'-d-9$ & $0$ & $1$ & $8$ \\ \hline
$0$ & $-9$ & $-10$ & $-17$ \\
$1$ & $-8$ & $-9$ & $-16$ \\
$8$ & $\boxed{-1}$ & $\boxed{-2}$ & $-9$
\end{tabular} \hspace{2cm}
\begin{tabular}{c|ccc}
$d'-d-12$ & $0$ & $1$ & $8$ \\ \hline
$0$ & $-12$ & $-13$ & $-20$ \\
$1$ & $-11$ & $-12$ & $-19$ \\
$8$ & $\boxed{-4}$ & $-5$ & $-12$
\end{tabular} \, .
\]
\vspace*{3mm}\\
The $3j^{\textrm{th}}$ table tells us how $\fractile \cap (\fractile-j)$ decomposes under the IFS, and can be interpreted in two ways. One is that the boxed entries represent all the edges out of the vertex $j$ in the MW graph depicted in Figure~\ref{fig:graph_example}. 
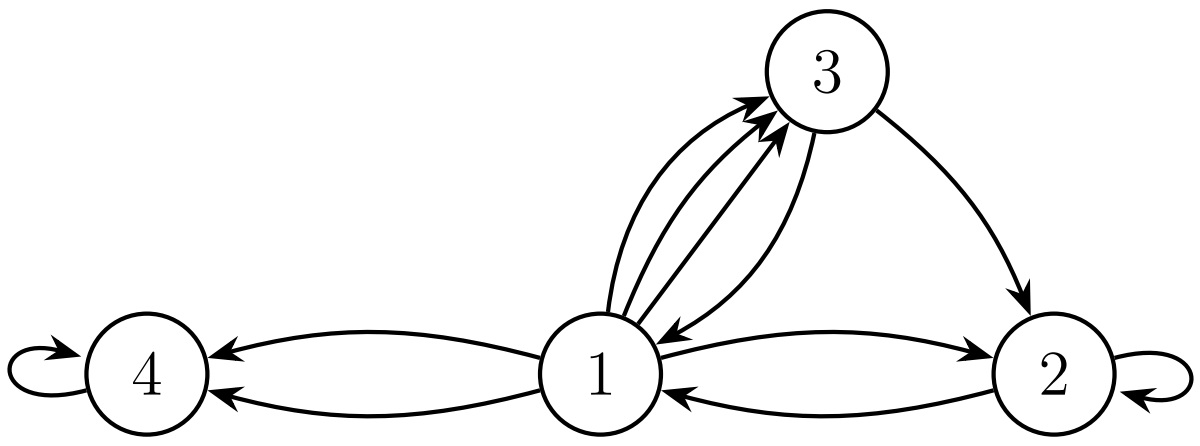
\begin{figure}[ht]
\input{Standalone_Graph_tikz}
\caption{MW graph for the boundary GIFS for the digit system $(3, \{0,1,8 \})$.} \label{fig:graph_example}
\end{figure}
The other is a simple count of those edges, which gives the contact matrix defined as follows. 
For each fixed nontrivial overlap $j \in V$, we let
\[
C_{k j} \,=\, \left| \bigl\{(d,d')\in\calD^2: |Qj+d-d'|=k\bigr\} \right|\,.
\] 
In this case, we obtain 
\[ 
C \,=\, \begin{pmatrix}0&1&1&0\\1&1&1&0\\3&0&0&0\\2&0&0&1\end{pmatrix}.
\]
Notice that this matrix is not irreducible. The fourth column represents the nontrivial overlap $\fractile \cap (\fractile - 4) = \{0\}$, a singleton. Application of the IFS cannot ``thicken'' this into overlaps for $j = 1, 2,$ or $3.$

According to Mauldin and Williams \cite{MauWil}, the Hausdorff dimension of the boundary (of the fractile $\fractile$) is the maximum of the Hausdorff dimensions on the strongly connected components of the MW graph, here given by the two subgraphs with vertices $W =\{1, 2, 3\} \subseteq V$ and $W'=\{4\}$. Because $C$ is block lower-triangular, its eigenvalues are the eigenvalues of the corresponding submatrix combined with the bottom-right diagonal entry $1$, and one checks that the Perron--Frobenius (PF) eigenvalue of $C$ is $\lambda=\frac{1+\sqrt{17}}{2}$. This then gives the boundary dimension of the fractile, that is, 
\[ \dim \partial\fractile \, =\,  \myfrac{\log\bigl(\frac{1+\sqrt{17}}{2}\bigr)}{\log(3)} \, \approx \, 0.856183 \, . \]

Importantly, for the proof to follow, the row sums of $C$ are all greater than 1 (i.e., at least~2). This means each nontrivial overlap makes up at least two different boundary pieces under iteration of the GIFS. 
\end{example}

\subsection{The contact matrix and its properties}
\label{sec:contact_matrix}
As mentioned at the end of the Example ~\ref{ex:boundary}, our aim is to establish a bound on the PF eigenvalue of a contact matrix associated to a~digit system $(Q,\calD)$ with full set of coset representatives. To do so, we show that each row sum of the contact matrix is at least two, which we prove in Proposition~\ref{prop:Natalie}.

We recall our convention of $d_\mathrm{min} = d_0 = 0$. 
As we set $d_i \equiv i \mod{Q}$, we refer to $i$ as the ``least positive residue'' mod $Q$ colloquially. We use the notation $[\cdot]:\mathbb{Z}\rightarrow\{0,1,\ldots,Q-1\}$ to denote the least positive residue modulo $Q$ such that $m\equiv [m]\mod Q$. With this notation, the following lemma holds.

\begin{lemma}
\label{lem:mod}
For a digit system $(Q,\calD)$ as above, 
    \[
    d_{[k]}-d_{[j]} \, \equiv\,  k-j\mod Q \, . 
    \]
In particular, $d_{[(k+1)m]}-d_{[km]}\equiv m\mod Q$. \qed
\end{lemma}

As explained above, we can attach a certain graph to a fractile. We prove a useful lemma characterizing what happens if we do not have a strongly connected graph. We emphasize that the element $C_{jk}$ of the contact matrix $C$ (or the edge set $E_{jk}$ in the MW graph) with $j,k\in V$ captures the number of solutions to
\[ 
d'-d - jQ \,=\, \pm k
\]
for different $(d,d') \in \calD \times \calD$. As we can identify $\partial_j\fractile$ with (a translate of) $\partial_{-j} \fractile$, we only label the matrix with $j,k\in V$, which are positive. However, for the upcoming computations, it is easier to work with $j$ and $\pm k$ rather than only $j,k\in V$. 

\begin{lemma}
    \label{lem:useful}
Let $(Q,\calD)$ be a digit system and let $m\in V$. Suppose there is no solution of the equation $d'-d-jQ=m$ with $j\in V$ and $d',d\in \calD$. 
Then for any $k$, $d_{[k+m]}-d_{[k]}=m-\ell Q$ for some $\ell \geq 0$. 
\end{lemma}
\begin{proof}
Observe that if $[k+m]-[k]\equiv m\mod Q$, then $d_{[k+m]}-d_{[k]}\equiv m\mod Q$. Therefore, 
\[ 
d_{[k+m]}-d_{[k]}\,=\, m+jQ\, ,
\]
for some $j\in \mathbb{Z}$. Since there is no solution for $m$ with $j\in V\subseteq \{1,2,\dots, L\}$, $j$ must be negative or zero.
\end{proof}

We now show the following claim, which gives, as its corollary, the desired lower bound on the boundary dimension. 
\begin{proposition}
\label{prop:Natalie}
Let $(Q,\calD)$ be a standard primitive digit system with a non-consecutive digit set. With the notation from above, let $m \in V \subseteq \{1,2,\cdots \lfloor L\rfloor \}$. Then, the row sum for $m$ is $\sum_{j \in V} |E_{jm}|\geqslant 2$ for each $j,m \in V$. Equivalently, for each $m$, there are at least two triples $(d',d,j)\in \calD \times \calD \times V$ such that $|d'-d-jQ|=m$.
\end{proposition}
\begin{proof}
\textbf{Case 1:} Suppose $m$ is a multiple of $Q$, say $jQ$. Then $d'-d-jQ=-m$ is true whenever $d'=d$, so the equation has $|\calD|=Q$ solutions and, by the assumptions, $Q \geq 2$. 

\textbf{Case 2:} Suppose $m$ is not a multiple of $Q$. First we show $d_{\mathrm{max}}-d-jQ=-m$ holds for some $d$ and some $j$. As $\calD$ consists of a full set of coset representatives, there exists one $d$ such that $d_{\mathrm{max}}-d \equiv -m \mod{Q}$. Equivalently, 
\[
d_{\mathrm{max}} +m \, = \, d+jQ
\]
for some $j\in\Z$. We show that $0<j\leqslant L$, thus, $(d_{\mathrm{max}},d,j)$ is a valid triple. 
Since $j = \tfrac{d_{\mathrm{max}} -d +m}{Q}$, we have 
\[ 
0\, <\, \myfrac{m}{Q} \, \leqslant \, \myfrac{d_{\mathrm{max}} -d +m}{Q} \, \leqslant \, \myfrac{d_{\mathrm{max}} +m}{Q} \, \leqslant \, \myfrac{L(Q-1) +L}{Q} \, =\, L \, . 
\]
Here, we used that $d_{\mathrm{max}}  = \diam(\fractile)(Q-1) = L(Q-1)$ and that $m\in V$. In particular, we obtained that the valid $j$ is positive.

So $d_{\mathrm{max}}-m=jQ$. Since $j<0$, $(d_{\mathrm{max}},d,j)$ is a valid triple. Thus the row sum corresponding to $m$ is at least 1. Now we must show that there is yet another triple $(d',d,j)$ such that $|d'-d-jQ|=m$. We separate this into two cases: $\gcd(m,Q)=1$ and $\gcd(m,Q)>1$.

\textbf{Case 2a:} Suppose $\gcd(m,Q)=1$. Let us establish, by contradiction, that there exists $(d',d,j)$ for which $d'-d-jQ=m$. Since $m$ is relatively prime to $Q$, we know that $\{[m],[2m], \dots , [Qm]\}$ is precisely $\{0,1,\ldots,Q-1\}$. From Lemma \ref{lem:mod}, we have 
\[ 
d_{[(k+1)m]}-d_{[km]} \,\equiv\,  m\mod Q \, .
\]
That is, $d_{[(k+1)m]}-d_{[km]} = m+jQ$.

To avoid the case that $d_{[(k+1)m]}-d_{[km]}-m=jQ$ for a positive $j \in V$, it must be that $d_{[(k+1)m]}-d_{[km]} \leq m$. Iteratively, we obtain 
\begin{align*}
d_{[m]}-d_{[0]} &\,=\, d_{[m]}\,\leq\, m \, ,\\
d_{[2m]}-d_{[m]} & \,\leq\, m \Rightarrow d_{[2m]} \,\leq\, 2m \, ,\\
\vdots\\
d_{[(Q-1)m]} - d_{[(Q-2)m]} & \,\leq\, m \Rightarrow d_{[(Q-1)m]} \,\leq\, (Q-1)m \,.
\end{align*}
From this, we see that $d_{\mathrm{max}}$, the maximum digit, is at most $(Q-1)m$. On the other hand, $m \leq L = \frac{d_{\mathrm{max}}}{Q-1}$, so $m(Q-1) \leq d_{\mathrm{max}}$. This implies that $d_{\mathrm{max}}=(Q-1)m=d_{[(Q-1)m]}$. Now, we work backwards. Since $d_{[(Q-1)m]} - d_{[(Q-2)m]} \leq m$, we see that $(Q-2)m \leq d_{[(Q-2)m]}$, implying $(Q-2)m = d_{[(Q-2)m]}$. Continuing in this fashion, we see that $d_{[km]}=km$ for $k=0,1, \dots , Q-1$. If $m>1$, this contradicts the assumption that the digit set is primitive and if $m=1$, this contradicts the assumption that the digit set is non-consecutive.  

\textbf{Case 2b:} Suppose $q=\gcd(m,Q) > 1$. Example \ref{ex:differences} will follow the proof to illustrate how this case differs from previous cases. 

Let us consider $\langle m \rangle =\{0,[m],[2m],\ldots,[(l-1)m]\}$, the cyclic subgroup of $\mathbb{Z}/Q\mathbb{Z}$ generated by $m$. 
The group contains $\ell = Q/q$ elements, so the group $\mathbb{Z}/Q\mathbb{Z}$  can be divided into $q$ cosets of the form $j+\langle m\rangle $, $j=0,1,\ldots,q-1$.  This induces a partition $\calD$ into $q$ disjoint sets of the form $\calD_{m,j}=\{d_{[j+km]}, k=0,\ldots,\ell -1\}$. 
Crucially, if $(d,d',j)$ satisfies $d-d'-jQ=\pm m$, then $d,d'$ must be elements of the same coset. 

Now, if we suppose that for a given $m$ there is no solution of the equation $d'-d-jQ=m$ with $j\in V$ and $d',d\in \calD$,  by Lemma~\ref{lem:useful}, we have 
$d_{[m]}-d_{[0]}=d_{[m]}=m-j_1Q$ for $j_1\geq 0$. (The case that $j>0$ can happen if the digit set is spread out.)

Inductively, we obtain
\begin{align*}
    d_{[2m]}-d_{[m]}&\,=\,d_{[2m]}-m+j_1Q \,=\, m-j_2Q \, \Longrightarrow\,  d_{[2m]}\,=\,2m-(j_1+j_2)Q \, ,\\
    \vdots & \\
    d_{[\ell m]}&\,=\, \ell m-(j_1+\ldots+j_{\ell})Q\, .
\end{align*}
So $d_{[(\ell-1)m]}=(\ell-1)m-(j_1+\ldots+j_{\ell-1})Q.$
Since $\ell m = \ell \frac{m}{\gcd(m,Q)} Q$ is a multiple of $Q$ (recall $q=\gcd(m,Q)$ and $\ell=Q/q$), 
we have 
\[ 
- d_{[(\ell-1)m]} -  d_0 - d_{[(\ell-1)m]} \, = \,  d_{[\ell m]} - d_{[(\ell-1)m]} \, \equiv \, m \mod Q \, . 
\]
This can be equivalently rewritten as 
\[ 
d_{[(\ell-1)m]} - d_0 - kQ \, = \, -m \, ,
\]
for a suitable choice of $k$ (and one checks that $k$ satisfies the bounds given on $V$) showing that we have an appropriate triple for $-m$.

Now, we can repeat the same argument for $j=1,2,\ldots q-1$ ---  we consider the equation  $d_{[j+m]}-d_{[j]}=m-j_1 Q$ (Note: this may be a different $j_1$ from above, but $j_1\geq0$ still), and the same computation then yields $-m$ for each coset. 
\end{proof}

\begin{example} \label{ex:differences}
We provide some illustrative examples when $\gcd(m,Q)>1$, as in Case 2b.
Let $Q = 6$, and consider $\calD_1 = \{0, 4, 8, 21, 25, 29\}$ and $\calD_2 = \{0, 2, 4, 21, 23, 25\}$. The difference $\calD_i - \calD_i$ tables are below:
\begingroup
\fontsize{11pt}{12pt}\selectfont
\renewcommand{\section}[2]{}%
\[
\begin{tabular}{c|cccccc}
$\calD_1 - \calD_1$ & $0$ & $4$ & $8$ & $21$ & $25$ & $29$\\ \hline
$0$ & $0$ & $-4$ & $\boxed{-8}$ & $-21$ & $-25$ & $-29$\\
$4$ & $4$ & $0$ & $-4$ & $-17$ & $-21$ & $-25$\\
$8$ & $\boxed{8}$ & $4$ & $0$ & $-13$ & $-17$ & $-21$\\
$21$ & $21$ & $17$ & $13$ & $0$ & $-4$ & $\boxed{-8}$ \\
$25$ & $25$ & $21$ & $17$ & $4$ & $0$ & $-4$\\
$29$ & $29$ & $25$ & $21$ & $8$ & $4$ & $0$
\end{tabular}
\hspace{1cm}
\begingroup
\renewcommand{\arraystretch}{1.11}
\begin{tabular}{c|cccccc}
$\calD_2 - \calD_2$ & $0$ & $2$ & $4$ & $21$ & $23$ & $25$\\ \hline
$0$ & $0$ & $-2$ & $-4$ & $-21$ & $-23$ & $-25$\\
$2$ & $2$ & $0$ & $-2$ & $-19$ & $-21$ & $-23$\\
$4$ & $4$ & $2$ & $0$ & $-17$ & $-19$ & $-21$\\
$21$ & $21$ & $19$ & $17$ & $0$ & $-2$ & $-4$\\
$23$ & $23$ & $21$ & $19$ & $2$ & $0$ & $-2$\\
$25$ & $25$ & $23$ & $21$ & $4$ & $2$ & $0$
\end{tabular}
\endgroup
\]
\endgroup

For each example, the MW graph has vertex set $V = \{1, 2, 3, 4, 5\}$. Recall we are looking for triples $(d, d', j)$ such that $|d'-d-6j| \in V$ . In Example~\ref{ex:boundary}, we constructed difference tables for various values of $j$. Alternatively, we can identify values that are congruent to a vertex mod 6. For $\calD_1$, we see that $8 \equiv 2 \mod 6$, appears. Thus, the adjacency matrix will contain edges terminating at vertex 2. However, neither table contains any values equivalent to $4 \mod 6$ (and not equal to 4), which means neither graph will have edges terminating at vertex 4. In such cases, Case 2b indicates how to proceed.
\end{example}

\pagebreak

\begin{coro}
\label{cor:boundary}
Let $(Q,\calD)$ be a primitive digit system with non-consecutive digits. Then, the Hausdorff dimension of the boundary of the fractile $\fractile$ is positive. 
\end{coro}
\begin{proof}
    Recall that the Hausdorff dimension of the attractor of the GIFS describing the boundary is given by $\frac{\log \lambda}{\log Q}$, where $\lambda$ is the PF eigenvalue of the contact matrix $C$ of the largest connected component of the MW graph. The Collatz--Wielandt formula \cite[Eq.~8.3.3]{Mey00} provides the following estimate for the PF eigenvalue $\lambda$ of $C$. This holds in particular for the largest connected component of the MW graph. Therefore,
    \[
    \lambda \, \geq \, \min_i \myfrac{[C\textbf{x}]_i}{\textbf{x}_i}
    \]
    for any non-negative vector $\textbf{x} \ne \textbf{0}$. If we set $\textbf{x}$ to be the column vector of all 1's, then the right-hand side is precisely the row sums. By Proposition~\ref{prop:Natalie}, the row sums are at least two and the claim follows. 
\end{proof}

\subsection{Proof of the main theorem}
To prove the main theorem, Theorem~\ref{thm:cantorval} (or the second part of Theorem~\ref{thm:intervalorcantorval}), we need the following lemma, which might be of independent interest. 

\begin{lemma}\label{lem:unionnotinterval}
Let $\fractile$ be the digit tile for a non-consecutive, standard, primitive digit system. Then no finite union of integer translates of $\fractile$ is an interval.
\end{lemma}

\begin{proof}
Consider the finite union 
 \[
 S = \bigcup_{j=1}^N(\fractile + k_j),\mbox{  where }k_1 < k_2< \cdots < k_N \in \N \, .
 \]   
 The diameter of $S$ is $k_N - k_1 + \diam(\fractile).$ 
 If $S$ is an interval, this is also its Lebesgue measure. 
 Since the interiors of integer translates of $\fractile$ are disjoint, the tiles that comprise $S$ are measure disjoint. Each of these has measure 1, so $\vol(S)=N$. 
 But $k_N -k_1 \geq N-1$, and $\diam(\fractile)>1$ by Lemma \ref{lem:localisation}, so the diameter of $S$ is strictly larger than $N$ and it is not an interval.
\end{proof} 

\begin{theorem}
\label{thm:cantorval}
The digit tile arising from a standard primitive digit system with non-consecutive digits is a Cantorval.
\end{theorem}

\begin{proof}
We must show that $\fractile$ is compact, is the closure of its interior, has uncountably many connected components, and has no isolated connected components. 

First, the compactness follows from the Heine--Borel theorem, since Theorem \ref{thm:properties_general}(\ref{item:closureofinterior}) tells us that $\fractile$ is the closure of its interior and Lemma \ref{lem:localisation} tells us that $\fractile$ is bounded. Alternatively, one may see that $\fractile$ is compact as it is the attractor of an IFS.

Since $\fractile$ contains at most countably many connected components that are nontrivial intervals, at most countably many elements of $\partial \fractile$ are endpoints of intervals. The rest of the connected components of $\fractile$ must be singletons and therefore also elements of $\partial \fractile$. But $\partial \fractile$ is uncountable since it has Hausdorff dimension strictly greater than 0 by Corollary~\ref{cor:boundary}. This ensures that $\fractile$ has uncountably many connected components.

Since $\fractile$ is the closure of its interior, none of the singleton components can be isolated. We need to rule out the existence of an isolated interval component $[a,b] \subseteq \fractile$.
Suppose there is such a component, in which case there is an $\epsilon>0$ such that $\fractile \cap [a- \epsilon,b+\epsilon] = [a,b]$. We can therefore choose an $N$ so that $Q^{-N}\diam(\fractile)<\epsilon$. Since $F^N(\fractile) = \fractile,$ this means that $[a,b]$ is the union of translates of $Q^{-N}\fractile$, which implies that the interval $[Q^Na,Q^Nb]$ is a union of translates of $\fractile$. This contradicts Lemma \ref{lem:unionnotinterval}. Thus $\fractile$ does not contain any isolated intervals and therefore no isolated components, which completes the proof.
\end{proof}

\section{Behavior of the boundary dimension}
We already know that whenever $\calD$ contains a gap, its digit tile is a Cantorval with nonzero boundary dimension. When the digit set is connected, the digit tile has only two boundary points and thus boundary dimension 0. In this section, we give a very simple example of a~family of Cantorvals, for which the dimension of the boundary tends to zero, and another example, for which we conjecture (based on the numerical evidence) the opposite behavior.  

We start with an example showing that by minimizing the gaps in $\calD$, we can achieve arbitrarily small boundary dimension for some Cantorvals. 
\begin{example}
\label{ex:minimalgap}
Let $\fractile^{}_{Q}$ be the digit tile corresponding to $(Q, \{0, 2, 3, 4, \cdots, Q-1, Q+1\}$, where $Q > 3$. The case with $Q = 7$ is pictured in Figure \ref{fig:mingap}.
Since the contact matrix records the overlaps of $\fractile^{}_{Q}$ with its integer translates, and $\fractile^{}_{Q}$ lies in the interval $[0, \frac{Q+1}{Q-1}]$, we only need to consider the number of overlaps of $\fractile^{}_{Q}$ and $\fractile^{}_{Q} -1$. One can show that there are precisely 3 intersections, and thus the contact matrix is the $1 \times 1$ matrix $C = (3)$.
\begin{figure}[ht]
    \centering
    \includegraphics[width=0.55\linewidth]{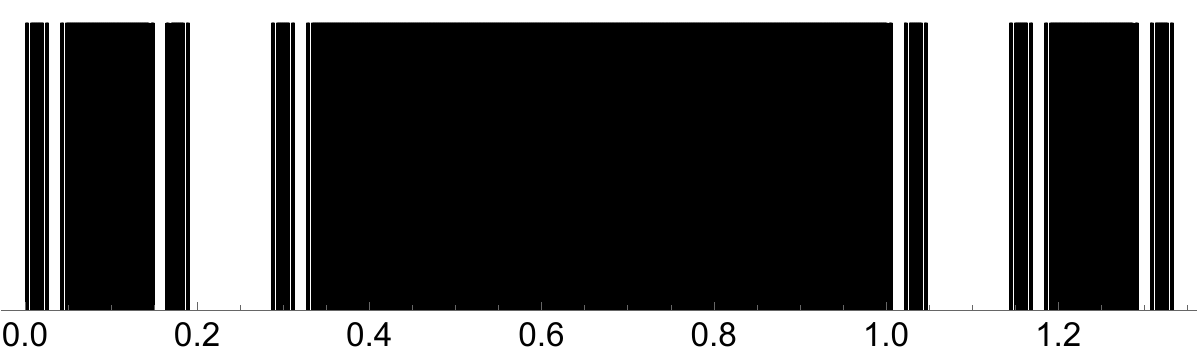}
    \vspace*{-2mm}
    \caption{Minimally-gapped digit tile for $Q = 7$.}
    \label{fig:mingap}
\end{figure}
Since in all these cases, the PF eigenvalue is $\lambda = 3$, the dimension of the boundary is
\[
\dim_{\mathrm{H}}\partial \fractile^{}_{Q} \, = \, \myfrac{\log3}{\log Q}\, \xrightarrow{\ Q\to \infty \ }\,  0 \, ,
\]
as promised.
\end{example}

\subsection{Family $\calD = \{-1, \ts 0,\ts 3k+1\} $}
\label{sec:conjecture}
\begin{figure}[ht]
\includegraphics[width=.8\textwidth]{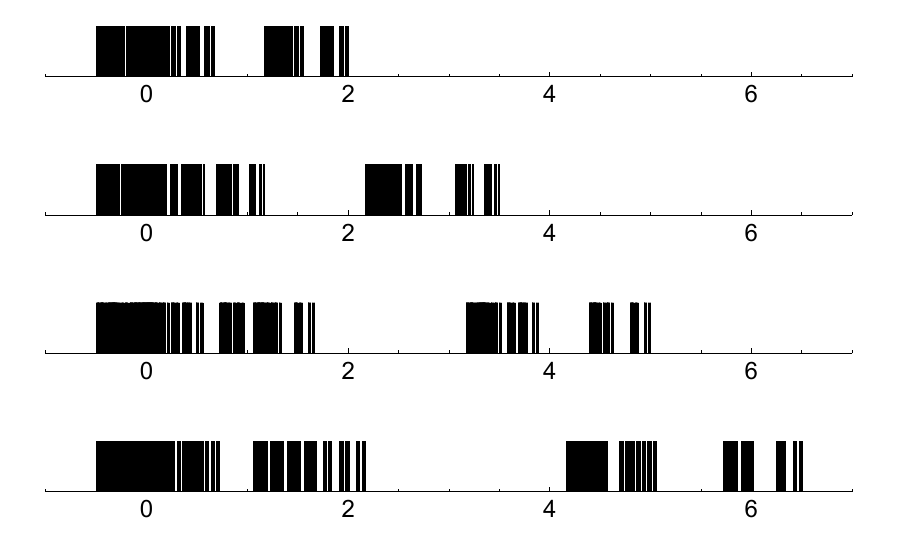}
\vspace*{-2mm}
\caption{The fractiles $\fractile$ for digit systems $(3,\{-1,0,3k+1\})$ with $3k+1 = 4, 7, 10, 13$.}
\label{fig:cantorvals}
\end{figure}

In this section, we study a particular family of digit systems with expansion $Q=3$ and digit set $\calD = \{-1, \ts 0,\ts 3k+1\}$\footnote{We decided to set $d_{\mathrm{min}} = -1$ as the resulting equations are slightly shorter in this case. However, the reader may shift the digit set by $1$ and obtain the same results.}, which provides a sufficiently rich, yet approachable family of examples. 
Below, Figure~\ref{fig:cantorvals} shows the first four Cantorval digit tiles ($k= 1, 2, 3, 4$).

As the family is simple enough, we derive an explicit form of the contact matrix for the boundary for each $k$. This will give us the numerical evidence for the desired boundary dimension.  

We derive the GIFS for the digit system. For the digit tile, we have $\fractile\subseteq \bigl[\tfrac{-1}{2}, \tfrac{3k+1}{2} \bigr]$, and so the possible intersections are given by translates $V\subseteq \{1, \dots \ell+1\}$. If $3k+1=2\ell$, then we can further reduce to $V\subseteq \{1, \dots \ell\}$. If $3k+1 = 2\ell+1$, one easily checks that the translates by $\pm (\ell+1)$ constitute singleton intersections, and they do not affect the contact matrix in a way relevant to the Hausdorff dimension calculation. Therefore, we can also in this case consider  $V\subseteq \{1, \dots \ell\}$. 

\textbf{Case 1:} Suppose $3k+1$ is even.
We have $3k+1 = 2\ell$ with $k < \ell$ and the set $\fractile \subseteq [\tfrac{-1}{2}, \, \ell \,]$. The possible translates of $\fractile$ which might have a non-empty nontrivial intersection with $\fractile$ itself are $\{\pm 1, \, \dots, \, \pm \ell \}$. 
For these, one has,
\begin{align*}
    Q \partial \fractile^{}_{\ell} & \, = \, \partial \fractile^{}_{ \ell - 1}  -1 \, \cup \, \partial \fractile^{}_{  \ell}\, , \\
    Q \partial \fractile^{}_{\ell-1} & \, = \, \partial \fractile^{}_{\ell -4} -1 \, \cup \, \partial \fractile^{}_{\ell - 3}\, ,\\
    Q \partial \fractile^{}_{\ell - 2} & \, = \, \partial \fractile^{}_{\ell - 7} -1 \, \cup \, \partial \fractile^{}_{\ell - 6} ,\\
    \vdots \\
    Q \partial \fractile^{}_{\ell - k + 1} & \, = \, \partial \fractile^{}_{-\ell + 3} -1 \, \cup \, \partial \fractile^{}_{-\ell +4}\, , \\
    Q \partial \fractile^{}_{\ell - k} & \, = \, \partial \fractile^{}_{-\ell} -1 \, \cup \, \partial \fractile^{}_{\ell} -1 \, \cup \, \partial \fractile^{}_{-\ell + 1}\, ,\\
    Q \partial \fractile^{}_{\ell - k - 1} & \, = \, \partial \fractile^{}_{\ell - 2} -1 \, \cup \, \partial \fractile^{}_{\ell - 3} -1 \, \cup \, \partial \fractile^{}_{\ell - 1}  \, \cup \, \partial \fractile^{}_{\ell - 2}  \, \cup \, \partial \fractile^{}_{\ell - 2} +2\ell \, , \\
    Q \partial \fractile^{}_{\ell - k - 2} & \, = \, \partial \fractile^{}_{\ell - 5} -1 \, \cup \, \partial \fractile^{}_{\ell - 6} -1 \, \cup \, \partial \fractile^{}_{\ell - 4} \, \cup \,  \partial \fractile^{}_{\ell - 5} \, \cup \, \partial \fractile^{}_{\ell - 5} +2\ell\, , \\
    \vdots \\
    Q \partial \fractile^{}_{1} & \, = \, \partial \fractile^{}_{3} -1 \, \cup \, \partial \fractile^{}_{2} -1 \, \cup \, \partial \fractile^{}_{4} \, \cup \,  \partial \fractile^{}_{3} \, \cup \, \partial \fractile^{}_{3}  +2\ell\, .
\end{align*}
These already yield the contact matrix $C^{(2\ell)}$ of dimension $\ell$ times $\ell$ encoding the MW graph given by the IFS above. 
Note that $3k+1$ is an even number if and only if $k$ is odd, say $2m+1$. 
\[
C^{(2\ell)} \, = \,
\left (
\begin{array}{c|ccccc|ccccc|c|cccc}
1 & 0 & 0 & \cdots & 0 & 0 & 0 & 0 & \cdots & 0 & 0 & 2 & 0 & 0 & \cdots & 0 \\
1 & 0 & 0 & \cdots & 0 & 0 & 0 & 0 & \cdots & 0 & 0 & 1 & 1 & 0 & \cdots & 0 \\
0 & 0 & 0 & \cdots & 0 & 0 & 0 & 0 & \cdots & 0 & 0 & 0 & 3 & 0 & \cdots & 0 \\
0 & 1 & 0 & \cdots & 0 & 0 & 0 & 0 & \cdots & 0 & 1 & 0 & 1 & 0 & \cdots & 0 \\
0 & 1 & 0 & \cdots & 0 & 0 & 0 & 0 & \cdots & 0 & 1 & 0 & 0 & 1 & \cdots & 0 \\
0 & 0 & 0 & \cdots & 0 & 0 & 0 & 0 & \cdots & 0 & 0 & 0 & 0 & 3 & \cdots & 0 \\
0 & 0 & 1 & \cdots & 0 & 0 & 0 & 0 & \cdots & 1 & 0 & 0 & 0 & 1 & \cdots & 0 \\
0 & 0 & 1 & \cdots & 0 & 0 & 0 & 0 & \cdots & 1 & 0 & 0 & 0 & 0 & \cdots & 0 \\
\vdots & \vdots & \vdots & \ddots & \vdots & \vdots & \vdots & \vdots & \ddots & \vdots & \vdots & \vdots & \vdots & \vdots & \ddots & \vdots \\
0 & 0 & 0 & \cdots & 1 & 0 & 0 & 1 & \cdots & 0 & 0 & 0 & 0 & 0 & \cdots & 0 \\
0 & 0 & 0 & \cdots & 1 & 0 & 0 & 1 & \cdots & 0 & 0 & 0 & 0 & 0 & \cdots & 1 \\
0 & 0 & 0 & \cdots & 0 & 0 & 0 & 0 & \cdots & 0 & 0 & 0 & 0 & 0 & \cdots & 3 \\
0 & 0 & 0 & \cdots & 0 & 1 & 1 & 0 & \cdots & 0 & 0 & 0 & 0 & 0 & \cdots & 1 \\
0 & 0 & 0 & \cdots & 0 & 1 & 1 & 0 & \cdots & 0 & 0 & 0 & 0 & 0 & \cdots & 0 \\
\end{array}
\right )\, .
\]
The matrix is a square matrix with $3m+2$ columns and clearly of rank $2m+2$. We easily check that every row sum is greater than two, as expected. Therefore, we know that the PF eigenvalue satisfies $\lambda^{}_{\mathrm{max}}>1$, and $0<\log(\lambda^{}_{\mathrm{max}}) / \log(3) \leqslant 1$. 

\textbf{Case 2:} Suppose $3k+1$ is odd.
We have that $3k+1 = 2\ell+1$ with $k < \ell$ and the set $\fractile \subseteq [\tfrac{-1}{2}, \, \ell + \tfrac{1}{2} \,]$. The possible translates of $\fractile$ with a non-empty \emph{nontrivial} intersection with $\fractile$ itself are $\{\pm 1, \, \dots, \, \pm \ell \}$.

As above, we derive the intersections.
\begin{align*}
    Q \partial \fractile^{}_{\ell} & \, = \, \partial \fractile^{}_{\ell -2} -1 \, \cup \, \partial \fractile^{}_{\ell - 1} \, , \\
    Q \partial \fractile^{}_{\ell-1} & \, = \, \partial \fractile^{}_{\ell - 5} -1 \, \cup \, \partial \fractile^{}_{\ell - 4} \, ,\\
    Q\partial \fractile^{}_{\ell - 2} & \, = \, \partial \fractile^{}_{\ell - 8} -1 \, \cup \, \partial \fractile^{}_{\ell - 7}\, ,\\
    \vdots \\
    Q \partial \fractile^{}_{\ell - k + 1} & \, = \, \partial \fractile^{}_{-\ell + 1} -1 \, \cup \, \partial \fractile^{}_{-\ell + 2}\, , \\
    Q \partial \fractile^{}_{\ell - k} & \, = \, \partial \fractile^{}_{\ell} -1 \, \cup \, \partial \fractile^{}_{\ell - 1} -1 \, \cup \, \partial \fractile^{}_{-\ell} \, \cup \,  \partial \fractile^{}_{\ell} + 2\ell+1\, . \\
    Q \partial \fractile^{}_{\ell - k - 1} & \, = \, \partial \fractile^{}_{\ell - 3} -1 \, \cup \, \partial \fractile^{}_{\ell - 4} -1 \, \cup \, \partial \fractile^{}_{\ell - 2} \, \cup \, \partial \fractile^{}_{\ell - 3} \, \cup \, \partial \fractile^{}_{\ell - 3} +2\ell+1\, , \\
    Q \partial \fractile^{}_{\ell - k - 2} & \, = \, \partial \fractile^{}_{\ell - 6}  -1 \, \cup \, \partial \fractile^{}_{\ell - 7}  -1 \, \cup \, \partial \fractile^{}_{\ell - 5} \, \cup \, \partial \fractile^{}_{\ell - 6} \, \cup \, \partial \fractile^{}_{\ell - 6} +2\ell+1\, , \\
    \vdots \\
    Q \partial \fractile^{}_{1} & \, = \, \partial \fractile^{}_{3}  -1 \, \cup \, \partial \fractile^{}_{2} -1 \, \cup \, \partial \fractile^{}_{4}\, \cup\,  \partial \fractile^{}_{3} \, \cup \, \partial \fractile^{}_{3} +2\ell+1\, .
\end{align*}
Thus we obtain an integer matrix $C^{(2\ell+1)}$ of dimension $\ell$ times $\ell$ with $\ell = 3m$ encoding the MW graph.
\[
C^{(2\ell+1)} \, = \,
\left (
\begin{array}{ccccc|ccccc|c|cccc}
0 & 0 & 0 & \cdots & 0 & 0 & \cdots & 0 & 0 & 0 & 3 & 0 & 0 & \cdots & 0\\
1 & 0 & 0 & \cdots & 0 & 0 & \cdots & 0 & 0 & 1 & 1 & 0 & 0 & \cdots & 0\\
1 & 0 & 0 & \cdots & 0 & 0 & \cdots & 0 & 0 & 1 & 0 & 1 & 0 & \cdots & 0\\
0 & 0 & 0 & \cdots & 0 & 0 & \cdots & 0 & 0 & 0 & 0 & 3 & 0 & \cdots & 0\\
0 & 1 & 0 & \cdots & 0 & 0 & \cdots & 0 & 1 & 0 & 0 & 1 & 0 & \cdots & 0\\
0 & 1 & 0 & \cdots & 0 & 0 & \cdots & 0 & 1 & 0 & 0 & 0 & 1 & \cdots & 0\\
0 & 0 & 0 & \cdots & 0 & 0 & \cdots & 0 & 0 & 0 & 0 & 0 & 3 & \cdots & 0\\
0 & 0 & 1 & \cdots & 0 & 0 & \cdots & 0 & 0 & 0 & 0 & 0 & 1 & \cdots & 0\\
\vdots & \vdots & \vdots & \ddots & \vdots & \vdots & \ddots & \vdots & \vdots & \vdots & \vdots & \vdots & \vdots & \ddots & \vdots \\
0 & 0 & 0 & \cdots & 1 & 0 & \cdots & 0 & 0 & 0 & 0 & 0 & 0 & \cdots & 1\\
0 & 0 & 0 & \cdots & 0 & 0 & \cdots & 0 & 0 & 0 & 0 & 0 & 0 & \cdots & 3\\
0 & 0 & 0 & \cdots & 1 & 1 & \cdots & 0 & 0 & 0 & 0 & 0 & 0 & \cdots & 1\\
0 & 0 & 0 & \cdots & 1 & 1 & \cdots & 0 & 0 & 0 & 0 & 0 & 0 & \cdots & 0
\end{array} \right)\, . \]
The matrix has the same properties as in the previous case; the only difference is the rank, which is $2m$. As before, we conclude that $0< \log(\lambda^{}_{\mathrm{max}}) / \log(3) \leqslant 1$.

We illustrated various Cantorvals arising from this family in Figure~\ref{fig:cantorvals}. We note also that, to our knowledge, this is the first example of an entire family for which there is an explicit closed form for contact matrices. Although there exists a general algorithm to determine the neighborhood tiles, i.e., the tiles that have a non-trivial intersection and constitute the boundary (see \cite{GH94}), an explicit result for an entire class of digit systems has not yet been published. 

\begin{figure}
    \centering
    \includegraphics[width=0.85\linewidth]{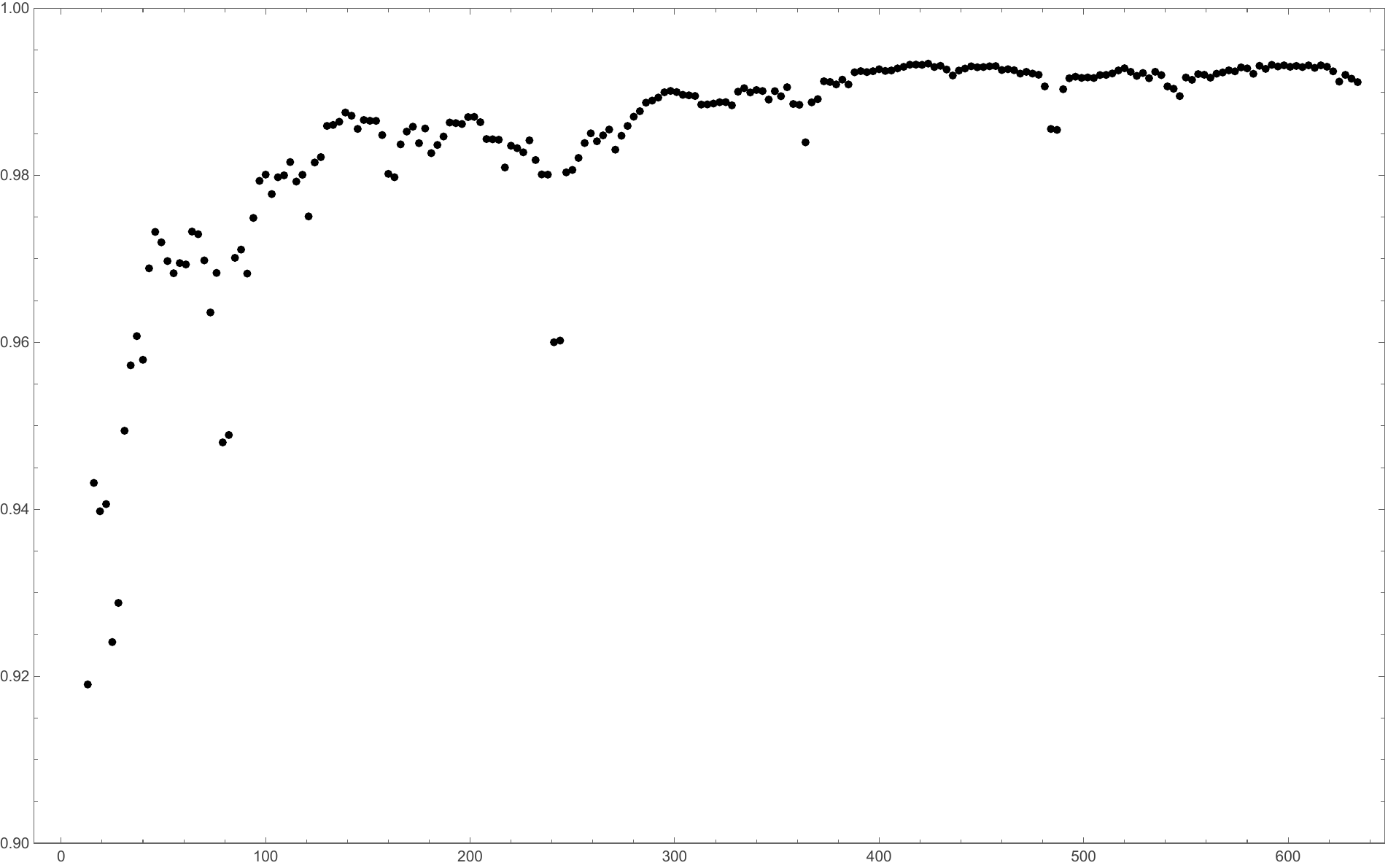}
    \caption{Boundary dimension of the digit tile $\fractile$ for $\bigl(3,\{-1,0,3k+1\}\bigr)$ for $3k+1$ varying from $4$ to $634$.}
    \label{fig:Boundary_dimension}
\end{figure}

\begin{table}[ht]
    \centering
    \begin{tabular}{c|c}
       $3k+1$  & $\dim \partial \ts \fractile$  \\
       \hline
        4 & 0.802260... \\
        7 & 0.856183... \\
        10 & 0.888345... \\
        13 & 0.919020... \\
        16 & 0.943164... \\
        19 & 0.939767... \\
        22 & 0.940627...
    \end{tabular}
    \caption{Boundary dimensions of the digit tile $\fractile$ for $\bigl(3,\{-1,0,3k+1\}\bigr)$ for various $3k+1$.}
\end{table}
\vspace*{-3mm}
Having the explicit forms of the contact matrices, one can compute the boundary dimensions for the family, as shown in Figure~\ref{fig:Boundary_dimension}. As one can see, the boundary dimension tends to increase as $k$ grows, but not monotonically. The exact dependence remains unclear, as is evident from Figure~\ref{fig:Boundary_dimension}. Nevertheless, we can synthesize this observation into the following conjecture first stated in Section~\ref{sec:intro}.

\begin{conj*}
Let $\fractile_{k}$ be the digit tile corresponding to $\bigl(3,\{-1,0,3k+1\}\bigr)$. Then, 
\[
\lim_{k\to \infty} \dim_H \partial\ts\bigl(\fractile_k\bigr) \, =  \, 1\, .
\]
\end{conj*}
There are certainly many other phenomena that warrant further investigation.

\section{Acknowledgments}
This work was begun at the July 27 to August 1, 2025 ``Directions in Aperiodic Order'' workshop at the Banff International Research Station. The authors are grateful to BIRS for hosting the workshop and to Anton Gorodetski for initial discussions on the topic.

JM acknowledges support from the Deutsche Forschungsgemeinschaft (DFG, German Research Foundation), through grant MA~12254/1 (Project Nr 579756950), and expresses his gratitude to Vassar College for their hospitality during his stay in December 2026, when the manuscript was finished.

\section*{AI declaration}
Apart from literature search and assistance with wording, the authors did not use any other AI capacities in this article. The authors developed the proofs and wrote the manuscript themselves, and take full responsibility for its content.

\end{document}

%% file: Standalone_Graph_tikz.tex
%\documentclass[tikz,border=8pt]{standalone}
%\usetikzlibrary{arrows.meta,positioning,calc}
%\begin{document}
\begin{tikzpicture}[
    >=Stealth,
    node distance=2.4cm,
    overlap/.style={
        circle,
        draw,
        thick,
        minimum size=8mm,
        inner sep=0pt,
        font=\large
    },
    lab/.style={font=\small, inner sep=1pt}
]

% Nodes
\node[overlap] (B1) at (0,0) {$1$};
\node[overlap] (B2) at (3,0) {$2$};
\node[overlap] (B3) at (1.5,2.0) {$3$};
\node[overlap] (B4) at (-3,0) {$4$};

% Edges
\draw[->,thick] (B1) to[bend left=15] node[lab, below] {} (B2);
\draw[->,thick] (B2) to[bend left=15] node[lab, above] {} (B1);

\draw[->,thick] (B3) to[bend left=25] node[lab, left] {} (B1);
\draw[->,thick] (B3) to[bend left=15] node[lab, right] {} (B2);

\draw[->,thick] (B1) to[bend left=30] node[lab, above] {} (B3);

\draw[->,thick] (B1) to[bend left=15] node[lab, above] {} (B3);

\draw[->,thick] (B1) to[bend left=0] node[lab, above] {} (B3);

\draw[->,thick] (B1)to[bend left=15] node[lab, above] {} (B4);
\draw[->,thick] (B1) to[bend left=-15] node[lab, above] {} (B4);

% Loops
\draw[->,thick] (B2) edge[loop right] node[lab] {} (B2);
\draw[->,thick] (B4) edge[loop left] node[lab] {} (B4);

\end{tikzpicture}

%\end{document}